\documentclass[12pt,reqno]{amsart}
\usepackage{amsmath, amssymb, amsfonts, amsthm, xcolor}
\usepackage{mathtools}
\usepackage{hyperref}
\newtheorem{thm}{Theorem}[section]
\newtheorem{lem}[thm]{Lemma}
\newtheorem{prop}[thm]{Proposition}
\theoremstyle{definition}
\newtheorem{dfn}[thm]{Definition}

\theoremstyle{plain}

\numberwithin{equation}{section}
\usepackage[a4paper, top = 1.1in, bottom = 1.1in, left = 1.1in, right = 1.1in]{geometry}
\numberwithin{equation}{section}

\newcommand{\Z}{\mathbb{Z}}

\newcommand{\F}{\mathbb{F}}

\newcommand{\mcO}{\mathcal{O}}

\newcommand{\mfb}{\mathfrak{b}}

\newcommand{\n}{\mathfrak{n}}
\newcommand{\p}{\mathfrak{p}}

\newcommand{\GL}{\mathrm{GL}}

\newcommand{\ord}{\mathrm{ord}}

\def\1{1\!\!1}

\newcommand{\psmat}[4]{\bigl( \begin{smallmatrix} #1 & #2 \\ #3 & #4 \end{smallmatrix} \bigr)}

\newcommand{\cP}{\mathcal{P}}

\newcommand{\cK}{\mathcal{K}}

\title[An integral basis for $\Gamma_0(\n)$]{Existence of an integral basis for Drinfeld modular forms of level $\Gamma_0(\n)$}

\author{Tarun Dalal}
\email{tarun.dalal80@gmail.com\\ tarun.dalal@math.hr}
\address{
University of Zagreb\\  
Bijeni\v{c}ka Cesta 30 \\
10000 Zagreb\\
Croatia}

\begin{document}

\begin{abstract}
In this article we prove that the space of Drinfeld modular forms of weight $k$, type $l$ for $\Gamma_0(\n)$ has a basis consisting of Drinfeld modular forms whose expansion at the cusp $\infty$ has coefficients in $A:=\F_q[T]$.
\end{abstract}

\maketitle

\section{Introduction}\label{Introduction}

In the theory of classical modular forms, it is well known that the space of modular forms of weight $k$ for $\Gamma_0(N)$ has a basis consisting of forms with integral Fourier coefficients. In the function field setting, it is believed that the space of Drinfeld modular forms of weight $k$, type $l$ for $\Gamma_0(\n)$ has an integral basis (i.e., a basis consisting of Drinfeld modular forms whose $t$ expansion at the cusp $\infty$ has coefficients in $A:=\F_q[T]$), but a complete proof is not known in general. More precisely, this is known only for the following cases: for $\n=A$ by Gekeler (\cite{Gek88}), for $\deg \n=1$ by \cite{DK2} (the type $0$ case was first proved in \cite[Proposition 4.6.2]{Cor97}), for $\deg \n=2$ by \cite{Dal}. For arbitrary level, Armana proved the existence of basis with coefficients in $A[1/\n]$ only for space of the doubly cuspidal Drinfeld modular forms of weight $2$, type $1$ (\cite[Section 4.2]{Arm08}).

In this article, for every monic non-constant polynomial $\n$, we prove that the space of Drinfeld modular forms of weight $k$, type $l$ for $\Gamma_0(\n)$ has an integral basis.  
Our main result is the following:

\begin{thm}\label{main theorem}
Let $\n$ be a non-constant monic polynomial in $A$, $k\in\Z$ and $l\in\Z/(q-1)\Z$. Then the $A$-module $M_{k,l}(\Gamma_0(\n))_A$ is free of rank $\dim_C M_{k,l}(\Gamma_0(\n))$, and every $A$-basis of $M_{k,l}(\Gamma_0(\n))_A$ is a $C$-basis of $M_{k,l}(\Gamma_0(\n))$. The same holds for $S_{k,l}(\Gamma_0(\n))_A$ and $S_{k,l}(\Gamma_0(\n))$. In particular, the space $M_{k,l}(\Gamma_0(\n))$ (resp., $S_{k,l}(\Gamma_0(\n))$) has a basis consisting of Drinfeld modular forms (resp., cusp forms) with coefficients in $A$.
\end{thm}

We say that a Drinfeld modular form has coefficients in $A$ (or in $C$) if its $t$-expansion at the cusp $\infty$ has coefficients in $A$ (or $C$) (see \S\ref{notation subsection}, \S\ref{subsection forms} for notations and definitions). The proof of Theorem \ref{main theorem} contains two steps: (i) the $K$-vector space $M_{k,l}(\Gamma_0(\n))_K$ has dimension $\dim_CM_{k,l}(\Gamma_0(\n))$, i.e., $M_{k,l}(\Gamma_0(\n))$ has a basis consisting of Drinfeld modular forms with coefficients in $K$, and (ii) the coefficients of the elements in $M_{k,l}(\Gamma_0(\n))_K$ have bounded denominators. For prime level, (ii) was observed by Vincent (cf. \cite[Remark 5]{Vin15}). For the primes of $A$ not dividing $\n$, (ii) can also be deduced from the work of Hattori on Drinfeld modular forms over $A[1/\n]$ (cf. \cite[Proposition 4.8]{Hat21}). We prove (i) and (ii) for every level $\n$, weight $k$ and type $l$. 

 Let $\cK=C(j,j(\n z))$ be the function field of the Drinfeld modular curve $X_0(\n)$ and $\cK_K:=K(j,j(\n z))\subseteq\cK$.

In the first step, we prove (i) i.e., the existence of a $K$ basis (cf. Proposition \ref{rationality}). For this, we write $M_{k,l}(\Gamma_0(\n))=g_1^{\,s}h^l\cdot L(D_{k,l})$ and $S_{k,l}(\Gamma_0(\n))=g_1^{\,s}h^l\cdot L(D'_{k,l})$ for a suitable integer $s$ and divisors $D_{k,l}$ and $D'_{k,l}$ on $X_0(\n)$ (cf. Lemma \ref{forms as sections}). The main observation is that every coefficient of $D_{k,l}$ and $D'_{k,l}$ is determined by the valuation of $j$ at a point lying over $j=0$ or $j=\infty$. By the results of Drinfeld, Gekeler and Schweizer (\cite{Dri74}, \cite{Gek86b}, \cite{Sch97}, \cite{Gek01}; see also \cite{PW15}), $\cK_K$ is the function field of a smooth model $X_K$ of $X_0(\n)$ over $K$, i.e., $X_K\times_KC\cong X_0(\n)$ (cf. Proposition \ref{model over K}). Since $K$ is not a perfect field, this is not enough to descend $D_{k,l}$ to $X_K$. If the residue field of a closed point $P$ of $X_K$ is not separable over $K$, then the pull-back of $P$ to $X_0(\n)$ is not a reduced divisor. So we also need that the points of $X_K$ lying over $j=0$ and $j=\infty$ have separable residue fields over $K$ (cf. Proposition \ref{separable residue fields}). For the points over $j=\infty$, i.e., for the cusps, this follows from the results of Gekeler and Schweizer (\cite{Gek86b}, \cite{Sch97}, \cite{Gek01}). For the points over $j=0$, whose fields of definition are not worked out in \cite{Gek01} (cf. \cite[Remark 7.4]{Gek01}), we use that $j$ vanishes to order $q+1$ at the corresponding points of $\Omega$, and that $q+1$ is prime to $p$. Then $D_{k,l}$ and $D'_{k,l}$ are the pull-backs of divisors on $X_K$ with the same coefficients, and (i) follows by flat base change.

In the second step, we prove (ii) i.e., bounded denominator (cf. Proposition \ref{bounded denominators}). Every element of $\cK_K$ which has poles only over $j=0$ and $j=\infty$ is integral over $K[j,1/j]$. Since the $t$-expansions of $j$, $1/j$ and $j(\n z)$ belong to $A((t))$ and $A[[t]]$ is a normal domain, it follows that the $t$-expansion of such an element has bounded denominators. Since $A$ is a principal ideal domain, Theorem \ref{main theorem} then follows easily. 

In an upcoming article (\cite{Dal2}), we will describe an algorithm for computing a basis of $M_{k,l}(\Gamma_0(\n))$, for any level, weight and type.

\section{Preliminaries}\label{Preliminaries}

\subsection{Notations}\label{notation subsection}
Let $q$ be a power of a prime $p$.  We use the following notations.
\begin{itemize}
\item Let $A=\F_q[T]$, $K=\F_q(T)$, $K_\infty=\F_q((\frac1T))$, and let $C$ be the completion of an algebraic closure of $K_\infty$. Let $\Omega=C-K_\infty$ be the Drinfeld upper half-plane, and for $z\in\Omega$, let $|z|_i:=\inf_{x\in K_\infty}|z-x|$, where $|\cdot|$ denotes the absolute value on $C$ normalized by $|T|=q$.
\item Let $A_+$ denote the set of monic polynomials in $A$. For $a\in A$, we write $|a|:=q^{\deg a}$.
\item Let $\rho$ be the Carlitz module, i.e., $\rho_T(X)=TX+X^q$. For $a\in A$, we write $\rho[a]:=\{x\in C:\rho_a(x)=0\}$ and $f_a(X):=X^{|a|}\rho_a(1/X)\in A[X]$.
\item Let $L=\tilde\pi A$ be the lattice of the Carlitz module (i.e., $\tilde\pi\in C$ is a Carlitz period, cf. \cite[(4.1)]{Gek88}), $e_L(z)=z\prod_{0\ne\lambda\in L}(1-\frac z\lambda)$ and $t(z)=1/e_L(\tilde\pi z)$. For $a\in A_+$, we have $t_a(z):=t(az)=t^{|a|}/f_a(t)$ (cf. \cite[(6.2)]{Gek88}).
\end{itemize}
For $a\in A_+$, the polynomial $f_a(X)$ belongs to $1+X^{q-1}A[X^{q-1}]$ (cf. \cite[(4.6)]{Gek88}).

Throughout the article, we fix a non-constant polynomial $\n\in A_+$. By abuse of notations we write $\n$ for the polynomial and the ideal generated by it. For a ring $R'\subseteq C$, $R'[[t]]$ (resp., $R'((t))$) denotes the ring of formal power series (resp., formal Laurent series) in $t$ with coefficients in $R'$, and similarly for other variables. For a non-zero series $G=\sum_ic_it^i\in C((t))$, we write $\ord_tG:=\min\{i:c_i\ne0\}$, and similarly for other variables. If a function has an expansion in $t$, then by $\ord_t$ of this function we mean $\ord_t$ of its expansion.

\subsection{Drinfeld modular forms}\label{subsection forms}
Let $\Gamma_0(\n)$ be the group of matrices $\psmat{a}{b}{c}{d}\in\GL_2(A)$ with $c\equiv0\pmod{\n}$. Any $\gamma=\psmat{a}{b}{c}{d}\in\GL_2(K_\infty)$ acts on $\Omega$ via $\gamma z:=\frac{az+b}{cz+d}$. Let $k\in\Z$ and $l\in\Z/(q-1)\Z$. 
For a function $f:\Omega\to C$ and $\gamma=\psmat{a}{b}{c}{d}\in\GL_2(A)$, we define
\begin{equation}\label{slash operator}
(f|_{k,l}\gamma)(z):=(\det\gamma)^l(cz+d)^{-k}f(\gamma z).
\end{equation}
 For simplicity of notations we write $f|\gamma$ instead of $f|_{k,l}\gamma$ if $k$ and $l$ are clear from the context. 

\begin{dfn}[{cf. \cite[(5.7)]{Gek88}, \cite[(2.8.2)]{GR96}}]\label{definition of forms}
A holomorphic (resp., meromorphic) function $f:\Omega\to C$ is called a Drinfeld modular form (resp., meromorphic Drinfeld modular form) of weight $k$, type $l$ for $\Gamma_0(\n)$ if
\begin{enumerate}
\item[(i)] $f(\gamma z)=(\det\gamma)^{-l}(cz+d)^kf(z)$, i.e., $f|_{k,l}\gamma=f$, for all $\gamma=\psmat{a}{b}{c}{d}\in\Gamma_0(\n)$;
\item[(ii)] $f$ is holomorphic (resp., meromorphic) at the cusps.
\end{enumerate}
A Drinfeld modular form is said to be a cusp form if it vanishes at all cusps. We denote by $M_{k,l}(\Gamma_0(\n))$ (resp., $S_{k,l}(\Gamma_0(\n))$) the $C$-vector space of Drinfeld modular forms (resp., cusp forms) of weight $k$, type $l$ for $\Gamma_0(\n)$.
\end{dfn}

We briefly explain the meaning of (ii) (cf. \cite[(2.7), (2.8)]{GR96}). Every cusp is of the form $\sigma(\infty)$ with $\sigma\in\GL_2(A)$. For $\sigma\in\GL_2(A)$, let $\mfb_\sigma$ be the set of $b\in A$ with $\psmat{1}{b}{0}{1}\in\sigma^{-1}\Gamma_0(\n)\sigma$, and let $\eta_\sigma:=e_{\mfb_\sigma}^{-1}$, where $e_{\mfb_\sigma}(z)=z\prod_{0\ne b\in\mfb_\sigma}(1-\frac zb)$. This is the function $t(\sigma^{-1}\Gamma_0(\n)\sigma,\infty)$ of \cite[(2.7.3)]{GR96}.  If $f$ satisfies (i), then $f|\sigma$ is invariant under $\sigma^{-1}\Gamma_0(\n)\sigma$, and (ii) means that for every $\sigma\in\GL_2(A)$, there are $a_i\in C$ such that $f|\sigma=\sum_{i\ge0}a_i\eta_\sigma^{i}$. Similarly, $f$ is meromorphic at the cusps if  $f|\sigma=\sum_{i\ge i_0}a_i\eta_\sigma^{i}$ for some $i_0\in\Z$.
The order of $f$ at the cusp $\sigma(\infty)$ is $\ord_{\sigma(\infty)}f:=\ord_{\eta_\sigma}(f|\sigma)$, and it depends only on the cusp $\sigma(\infty)$ modulo $\Gamma_0(\n)$ (cf. \cite[(2.7.7), (2.8.4)]{GR96}). We say that $f$ vanishes at $\sigma(\infty)$ if $\ord_{\sigma(\infty)}f>0$.

Since $\Gamma_0(\n)$ contains the scalar matrices $\psmat{a}{0}{0}{a}$ with $a\in\F_q^\times$, we have $M_{k,l}(\Gamma_0(\n))=\{0\}$ if $k\not\equiv2l\pmod{q-1}$ (cf. \cite[(2.8.7)]{GR96}, \cite[(5.8)(i)]{Gek88}). In this case, Theorem \ref{main theorem} is trivial. Therefore, from now on we assume that $k\equiv2l\pmod{q-1}$.

Since $\psmat{1}{b}{0}{1}\in\Gamma_0(\n)$ for all $b\in A$, we have $\mfb_1=A$ and $\eta_1=e_A^{-1}=\tilde\pi t$, where $1$ denotes the identity matrix (cf. \cite[(4.1)]{Gek88}). Hence every meromorphic Drinfeld modular form $f$ for $\Gamma_0(\n)$ has a $t$-expansion $f=\sum_ia_f(i)t^i$ at $\infty$, which determines $f$ uniquely (cf. \cite[(5.7), (5.8)(iii)]{Gek88}), and $\ord_\infty f=\ord_tf$. For a ring $R$ with $A\subseteq R\subseteq C$, we say that $f$ has coefficients in $R$ if $a_f(i)\in R$ for all $i$, and we denote by $M_{k,l}(\Gamma_0(\n))_R$ (resp., $S_{k,l}(\Gamma_0(\n))_R$) the $R$-module of forms in $M_{k,l}(\Gamma_0(\n))$ (resp., $S_{k,l}(\Gamma_0(\n))$) with coefficients in $R$.

For a non-zero meromorphic function $f$ on $\Omega$ and $\tau\in\Omega$, we denote by $\ord_\tau f$ the order of $f$ at $\tau$, i.e., the integer $m$ such that $f(z)=(z-\tau)^mg(z)$ with $g$ holomorphic near $\tau$ and $g(\tau)\ne0$. If $f$ is a meromorphic Drinfeld modular form for $\Gamma_0(\n)$, then $\ord_{\gamma\tau}f=\ord_\tau f$ for all $\gamma\in\Gamma_0(\n)$.

Let $g_1$ be the Eisenstein series of weight $q-1$, type $0$ for $\GL_2(A)$, $h$ the Drinfeld cusp form of weight $q+1$, type $1$ for $\GL_2(A)$, $\Delta=-h^{q-1}$ and $j=g_1^{q+1}/\Delta$, as in \cite{Gek88}. Then
\begin{equation}\label{expansions of g1 h j}
\begin{gathered}
g_1\in1+t^{q-1}A[[t^{q-1}]],\qquad h\in-t\big(1+t^{q-1}A[[t^{q-1}]]\big),\\
j\in-t^{1-q}\big(1+t^{q-1}A[[t^{q-1}]]\big)
\end{gathered}
\end{equation}
(cf. \cite[(6.9), (9.1), (9.2)]{Gek88}). By \cite[Page 681 and (5.15)]{Gek88}, $h$ has no zeros on $\Omega$, and the zeros of $g_1$ on $\Omega$ are exactly the elliptic points of $\GL_2(A)$, with $\ord_\tau g_1=1$ at every such point $\tau$. Since $\Delta=-h^{q-1}$, the zeros of $j$ on $\Omega$ are exactly the zeros of $g_1$, and $\ord_\tau j=q+1$ for every such zero $\tau$.

\subsection{\texorpdfstring{The Drinfeld modular curve $X_0(\n)$}{The Drinfeld modular curve X0(n)}}\label{subsection curve}
The quotient $\Gamma_0(\n)\char`\\\Omega$ is the analytic space associated with a smooth irreducible affine curve over $C$, and by adding the finitely many cusps $\Gamma_0(\n)\char`\\\mathbb{P}^1(K)$, one obtains a smooth projective irreducible curve $X_0(\n)$ over $C$ (cf. \cite{Dri74}, \cite{Gek86a}, \cite[(2.2.1), (2.6), (2.7)]{GR96}, \cite[(3.1), (3.3)]{Gek01}). Its function field $\cK$ is the field of modular functions for $\Gamma_0(\n)$, i.e., of meromorphic Drinfeld modular forms of weight $0$, type $0$ for $\Gamma_0(\n)$. For a point $P$ of $X_0(\n)$, we denote by $v_P$ the normalized valuation of $\cK$ at $P$. For $0\ne\phi\in\cK$, we write $\mathrm{div}(\phi):=\sum_Pv_P(\phi)P$, and for a divisor $D$ on $X_0(\n)$, we denote by $L(D)$ the $C$-vector space consisting of $0$ and the functions $0\ne\phi\in\cK$ with $\mathrm{div}(\phi)+D\ge0$. 

\begin{lem}\label{orders and valuations}
Let $P$ be a point of $X_0(\n)$. There exists an integer $c_P\ge1$, which depends only on $P$, such that for every $0\ne\phi\in\cK$ the following holds.
\begin{enumerate}
\item[(a)] If $P$ is the image of $\tau\in\Omega$, then $\ord_\tau\phi=c_P\,v_P(\phi)$.
\item[(b)] If $P$ is the cusp represented by $\sigma(\infty)$ with $\sigma\in\GL_2(A)$, then $\ord_{\sigma(\infty)}\phi=c_P\,v_P(\phi)$.
\end{enumerate}
In particular, $\ord_\tau\phi$ (resp., $\ord_{\sigma(\infty)}\phi$) and $v_P(\phi)$ have the same sign.
\end{lem}

\begin{proof}
(a) By \cite[(2.10)]{GR96}, there are local parameters $x$ of $\Omega$ at $\tau$ and $y$ of $X_0(\n)$ at $P$ such that $x^e=y$, where $e\ge1$ is the order of $\mathrm{Stab}_{\Gamma_0(\n)}(\tau)/Z$ (which depends only on $P$) and $Z\cong\F_q^\times$ is the center of $\GL_2(A)$. Hence $\ord_\tau\phi=e\,v_P(\phi)$, and so (a) holds with $c_P=e$.

(b) By \cite[(2.7.6), (2.7.7)]{GR96}, if $\phi\in\cK$ is holomorphic at $P$ (resp., vanishes at $P$), then the $\eta_\sigma$-expansion of $\phi\circ\sigma$ belongs to $C[[\eta_\sigma]]$ (resp., to $\eta_\sigma C[[\eta_\sigma]]$). Let $y$ be a local parameter of $X_0(\n)$ at $P$, and write $c_P:=\ord_{\sigma(\infty)}y$. Then $c_P\ge1$, and $\ord_{\sigma(\infty)}u=0$ for every $u\in\cK$ such that $u$ and $1/u$ are holomorphic at $P$. Since every $0\ne\phi\in\cK$ is of the form $y^{v_P(\phi)}u$ with such a $u$, we get $\ord_{\sigma(\infty)}\phi=c_P\,v_P(\phi)$. Since $\ord_{\sigma(\infty)}\phi$ depends only on $P$ (cf. \S\ref{subsection forms}), so does $c_P$.
\end{proof}

\subsection{\texorpdfstring{The function field of $X_0(\n)$}{The function field of X0(n)}}\label{subsection modular polynomial}
By \cite[\S1]{Sch97} (see also \cite[Proposition 3.2]{Gek86b} and \cite[Proposition 4.9(ii)]{Gek01}), we have $\cK=C(j,j(\n z))$. By \cite{Bae92} (cf. \cite[Proposition 4.9(i)]{Gek01}), the modular polynomial $\cP_\n(X,Y)$ belongs to $A[X,Y]$, it is monic in $X$, and $\cP_\n(j(\n z),j)=0$. Hence $j(\n z)$ is algebraic over $K(j)$, and so
$$
\cK_K:=K(j,j(\n z))\subseteq\cK
$$
is a finite extension of $K(j)$. Since $t(\n z)=t^{|\n|}/f_\n(t)$, by \eqref{expansions of g1 h j} the $t$-expansions of $j$, $1/j$ and $j(\n z)$ belong to $A((t))$. Hence the $t$-expansion of every element of $\cK_K$ belongs to $K((t))$.

\section{\texorpdfstring{The curve $X_0(\n)$ over $K$}{The curve X0(n) over K}}\label{section model}

Let $X_K$ be the normal projective curve over $K$ with function field $\cK_K$ (cf. \cite[Proposition 7.3.13]{Liu02}). 
It is regular, and $j$ defines a finite flat morphism $j:X_K\to\mathbb{P}^1_K$ of degree $[\cK_K:K(j)]$. 
Mapping each closed point $P$ of $X_K$ to its local ring $\mcO_{X_K,P}$ (viewed as a subring of $\cK_K$), we obtain a bijection between the set of closed points of $X_K$ and the set of discrete valuation rings $R\subset\cK_K$ with $K^\times\subset R^\times$ (cf. \cite[Remark 15.24]{GW20}). 
For a closed point $P$ of $X_K$, we denote by $\kappa(P)$ its residue field and by $v_P$ the normalized valuation of $\cK_K$ at $P$. For $0\ne\phi\in\cK_K$ and for a divisor $D$ on $X_K$, we define $\mathrm{div}(\phi)$ and the $K$-vector space $L_K(D)$ as in \S\ref{subsection curve}. Then $L_K(D)=H^0(X_K,\mathcal{O}_{X_K}(D))$.

We recall the following result.

\begin{prop}[{cf. \cite[Proposition 3.2]{Gek86b}, \cite[\S1 and Proposition 5(a)]{Sch97}, \cite[Proposition 4.9(iii)]{Gek01}}]\label{model over K}
The curve $X_K$ is smooth over $K$, and $X_C:=X_K\times_KC$ is isomorphic to $X_0(\n)$, compatibly with the functions $j$ and $j(\n z)$. In particular, the natural map $\cK_K\otimes_KC\to\cK$ is injective, and $\cK$ is the fraction field of its image.
\end{prop}

We note that, by these references, $X_0(\n)$ has a model over $K$ with function field $\cK_K$, i.e., a curve over $K$ with function field $\cK_K$ whose base change to $C$ is $X_0(\n)$. Since $X_0(\n)$ is smooth and projective over $C$, so is this model over $K$. In particular, it is a normal projective curve over $K$ with function field $\cK_K$, and hence it is isomorphic to $X_K$ (cf. \cite[Proposition 7.3.13]{Liu02}).

We also need the following property of $X_K$, which is well known for the points over $j=\infty$ (cf. \cite[(2.1) and Propositions 3.2, 3.3]{Gek86b}, \cite[Proposition 1]{Sch97}, \cite[\S6]{Gek01}). For the points over $j=0$, i.e., for the elliptic points in the sense of \cite[(3.2)]{Gek01}, the fields of definition are not worked out in \cite{Gek01} (cf. \cite[Remark 7.4]{Gek01}) and we give a short proof.

\begin{prop}\label{separable residue fields}
Let $P$ be a closed point of $X_K$ with $j(P)\in\{0,\infty\}$. Then $\kappa(P)$ is a separable extension of $K$.
\end{prop}

\begin{proof}
First, assume $j(P)=\infty$. By Proposition \ref{model over K}, $X_K$ is the $K$-model of $X_0(\n)$ in \cite[Proposition 4.9(iii)]{Gek01}, so $P$ is a cuspidal prime divisor in the sense of \cite[(6.1)]{Gek01}. Hence $\kappa(P)$ lies between $K$ and the maximal real subfield $K^+(\n)$ of $K(\rho[\n])$ (cf. \cite[\S6 and Proposition 6.3(ii)]{Gek01}; see also \cite[(2.1) and Proposition 3.3]{Gek86b} and \cite[Proposition 1]{Sch97}). Since $K(\rho[\n])$ is a Galois extension of $K$ (cf. \cite{Hay74}, \cite[(4.5)]{Gek01}), $\kappa(P)$ is separable over $K$.

Next, let $j(P)=0$. Let $\kappa_s$ be the separable closure of $K$ in $\kappa(P)$. Then $\kappa(P)/\kappa_s$ is purely inseparable, $d:=[\kappa(P):\kappa_s]$ is a power of $p$ and $x^d\in\kappa_s$ for every $x\in\kappa(P)$. By the primitive element theorem, $\kappa_s=K(x_0)$, where the minimal polynomial $f$ of $x_0$ over $K$ is separable. 
Hence $\kappa_s\otimes_KC\cong C[X]/(f)\cong\prod_\iota C$, and
$$
\kappa(P)\otimes_KC\cong\prod_\iota B_\iota,\qquad B_\iota:=\kappa(P)\otimes_{\kappa_s,\iota}C,
$$
where $\iota$ runs over the $K$-embeddings of $\kappa_s$ into $C$, and $C$ is a $\kappa_s$-algebra via $\iota$. Each $B_\iota$ has dimension $d$ over $C$. Moreover, $b\mapsto b^d$ is a ring homomorphism from $B_\iota$ to $C$, since $(\sum_ix_i\otimes c_i)^d=\sum_i1\otimes\iota(x_i^d)c_i^d$. Hence every $b\in B_\iota$ is either a unit or nilpotent, consequently $B_\iota$ is a local ring whose maximal ideal consists of its nilpotent elements.
Let $P'$ be a point of $X_C$ lying over $P$, and let $\pi_P$ be a local parameter of $X_K$ at $P$. By Proposition \ref{model over K}, the local ring $\mcO_{X_C,P'}$ of $X_C$ at $P'$ is a discrete valuation ring, and $\mcO_{X_C,P'}/\pi_P\mcO_{X_C,P'}$ is the localization of $\kappa(P)\otimes_KC$ at $P'$, i.e., one of the above factors. Hence $v_{P'}(\pi_P)=d$, and $v_{P'}(\phi)=d\,v_P(\phi)$ for every $0\ne\phi\in\cK_K$. In particular, $d$ divides $v_{P'}(j)$. On the other hand, $P'$ is the image of a point $\tau\in\Omega$ with $j(\tau)=0$, so $q+1=\ord_\tau j=c_{P'}v_{P'}(j)$ (cf. \S\ref{subsection forms} and Lemma \ref{orders and valuations}(a)). Hence $d$ divides $q+1$. Since $d$ is a power of $p$, we get $d=1$, i.e., $\kappa(P)$ is separable over $K$.
\end{proof}
\section{\texorpdfstring{A basis with coefficients in $K$}{A basis with coefficients in K}}\label{section rationality}

Throughout this section we assume that, $k\equiv2l\pmod{q-1}$ with $0\le l\le q-2$, and write
$$
s:=\frac{k-(q+1)l}{q-1}\in\Z,\qquad F_{k,l}:=g_1^{\,s}\,h^l .
$$
Then $F_{k,l}$ is a meromorphic Drinfeld modular form of weight $k$, type $l$ for $\GL_2(A)$. By \eqref{expansions of g1 h j}, we have $F_{k,l}\in(-1)^lt^l\big(1+t^{q-1}A[[t^{q-1}]]\big)$. By \S\ref{Preliminaries}, for $\tau\in\Omega$ we have $\ord_\tau F_{k,l}=s$ if $j(\tau)=0$, and $\ord_\tau F_{k,l}=0$ otherwise.

For a point $P$ of $X_0(\n)$ (resp., a closed point $P$ of $X_K$) with $j(P)\in\{0,\infty\}$, we write $m_P:=|v_P(j)|\ge1$. 
We define the divisors
\begin{align*}
D_{k,l}&:=\sum_{j(P)=0}\Big\lfloor\frac{s\,m_P}{q+1}\Big\rfloor P+\sum_{j(P)=\infty}\Big\lfloor\frac{l\,m_P}{q-1}\Big\rfloor P\quad\text{on }X_0(\n),\\
D'_{k,l}&:=\sum_{j(P)=0}\Big\lfloor\frac{s\,m_P}{q+1}\Big\rfloor P+\sum_{j(P)=\infty}\Big(\Big\lceil\frac{l\,m_P}{q-1}\Big\rceil-1\Big)P\quad\text{on }X_0(\n),\\
D_{k,l}^K&:=\sum_{j(P)=0}\Big\lfloor\frac{s\,m_P}{q+1}\Big\rfloor P+\sum_{j(P)=\infty}\Big\lfloor\frac{l\,m_P}{q-1}\Big\rfloor P\quad\text{on }X_K,\\
D'^K_{k,l}&:=\sum_{j(P)=0}\Big\lfloor\frac{s\,m_P}{q+1}\Big\rfloor P+\sum_{j(P)=\infty}\Big(\Big\lceil\frac{l\,m_P}{q-1}\Big\rceil-1\Big)P\quad\text{on }X_K.
\end{align*}

\begin{lem}\label{forms as sections}
We have $M_{k,l}(\Gamma_0(\n))=F_{k,l}\cdot L(D_{k,l})$ and $S_{k,l}(\Gamma_0(\n))=F_{k,l}\cdot L(D'_{k,l})$.
\end{lem}

\begin{proof}
If $f$ is a meromorphic Drinfeld modular form of weight $k$, type $l$ for $\Gamma_0(\n)$, then $f/F_{k,l}\in\cK$, and conversely $F_{k,l}\phi$ is a meromorphic Drinfeld modular form of weight $k$, type $l$ for every $\phi\in\cK$. Thus we need to show that, for $0\ne\phi\in\cK$, the function $f:=F_{k,l}\phi$ is holomorphic on $\Omega$ and at the cusps if and only if $\mathrm{div}(\phi)+D_{k,l}\ge0$, furthermore $f$ is a cusp form if and only if $\mathrm{div}(\phi)+D'_{k,l}\ge0$. 
Let $c_P$ be as in Lemma \ref{orders and valuations}.

Let $\tau\in\Omega$ and $P$ be its image in $X_0(\n)$. If $j(\tau)\ne0$, then $\ord_\tau f=\ord_\tau\phi=c_Pv_P(\phi)$ by Lemma \ref{orders and valuations}(a). Since $c_P\ge1$, we have $\ord_\tau f\ge0$ if and only if $v_P(\phi)\ge0$. If $j(\tau)=0$, then by Lemma \ref{orders and valuations}(a) applied to $j$, we get $q+1=\ord_\tau j=c_Pm_P$. Hence
$$
\ord_\tau f=s+c_P\,v_P(\phi)=s+\frac{q+1}{m_P}v_P(\phi),
$$
which is non-negative if and only if $v_P(\phi)\ge-sm_P/(q+1)$, i.e., if and only if $v_P(\phi)+\lfloor sm_P/(q+1)\rfloor\ge0$, since $v_P(\phi)$ is an integer.

Now let $P$ be a cusp, represented by $\sigma(\infty)$ with $\sigma\in\GL_2(A)$. Since $g_1$ does not vanish at the cusp of $\GL_2(A)$, we have $\ord_{\sigma(\infty)}g_1=0$. 
Since $\Delta=-h^{q-1}$ and $j=g_1^{\,q+1}/\Delta$, we have $F_{k,l}^{\,q-1}=(-1)^lg_1^{\,k}j^{-l}$, and  $f^{q-1}=(-1)^lg_1^{\,k}\cdot j^{-l}\phi^{q-1}$ with $j^{-l}\phi^{q-1}\in\cK$. Hence, by Lemma \ref{orders and valuations}(b), we get
$$
(q-1)\ord_{\sigma(\infty)}f=\ord_{\sigma(\infty)}\big(j^{-l}\phi^{q-1}\big)=c_P\big(l\,m_P+(q-1)v_P(\phi)\big),
$$
which is non-negative if and only if $v_P(\phi)+\lfloor lm_P/(q-1)\rfloor\ge0$, and positive if and only if $v_P(\phi)+\lceil lm_P/(q-1)\rceil-1\ge0$. This proves the lemma.
\end{proof}

\begin{prop}\label{rationality}
Let $M_K:=M_{k,l}(\Gamma_0(\n))_K$ and $S_K:=S_{k,l}(\Gamma_0(\n))_K$. Then $M_K=F_{k,l}\cdot L_K(D^K_{k,l})$ and $S_K=F_{k,l}\cdot L_K(D'^K_{k,l})$, and the natural maps $M_K\otimes_KC\to M_{k,l}(\Gamma_0(\n))$ and $S_K\otimes_KC\to S_{k,l}(\Gamma_0(\n))$ are isomorphisms. In particular, $M_{k,l}(\Gamma_0(\n))$ and $S_{k,l}(\Gamma_0(\n))$ have bases consisting of Drinfeld modular forms with coefficients in $K$.
\end{prop}

\begin{proof}
We identify $X_C=X_K\times_KC$ with $X_0(\n)$ by Proposition \ref{model over K}. Let $P$ be a closed point of $X_K$ with $j(P)\in\{0,\infty\}$, and let $\pi_P$ be a local parameter of $X_K$ at $P$. By Proposition \ref{separable residue fields}, we have $\kappa(P)\otimes_KC\cong C^{[\kappa(P):K]}$. 
Hence the fibre 
of $X_C\to X_K$ over $P$ consists of $[\kappa(P):K]$ distinct points $P'$ of $X_C$, and $\pi_P$ generates the maximal ideal of $\mcO_{X_C,P'}$ for each such $P'$ (note that $\mcO_{X_C,P'}/\pi_P\mcO_{X_C,P'}\cong C$).
 Since the units of the local ring of $X_K$ at $P$ remain units in these local rings, we get $v_{P'}(\phi)=v_P(\phi)$ for every $0\ne\phi\in\cK_K$. In particular, $m_{P'}=m_P$. Since every point of $X_0(\n)$ lying over $j=0$ or $j=\infty$ lies over exactly one such $P$, the pull-back of the divisor $D^K_{k,l}$ (resp., $D'^K_{k,l}$) to $X_C$ is $D_{k,l}$ (resp., $D'_{k,l}$). We give the proof for $M_K$. The proof for $S_K$ is the same, with $D'_{k,l}$ and $D'^K_{k,l}$ instead of $D_{k,l}$ and $D^K_{k,l}$. Since $C$ is flat over $K$, by the flat base change theorem (cf. \cite[Chapter III, Proposition 9.3]{Har77}), we have
$$
L_K(D^K_{k,l})\otimes_KC\cong L(D_{k,l}),
$$
where the map is given by $\phi\otimes c\mapsto c\phi$. 
Hence, if $\phi_1,\dots,\phi_N$ is a $K$-basis of $L_K(D^K_{k,l})$, then it is a $C$-basis of $L(D_{k,l})$ Thus by Lemma \ref{forms as sections}, the Drinfeld modular forms $F_{k,l}\phi_1,\dots,F_{k,l}\phi_N$ form a $C$-basis of $M_{k,l}(\Gamma_0(\n))$.
Since $F_{k,l}\in A((t))$ and the $t$-expansions of the elements of $\cK_K$ belong to $K((t))$, these forms have coefficients in $K$. Hence $F_{k,l}\cdot L_K(D^K_{k,l})\subseteq M_K$. On the other hand, if $f_1,\dots,f_r\in K[[t]]$ are linearly independent over $K$, then they are linearly independent over $C$ (this can be checked from the $t$-expansion). Hence $\dim_KM_K\le\dim_CM_{k,l}(\Gamma_0(\n))=\dim_KL_K(D^K_{k,l})$. Therefore $M_K=F_{k,l}\cdot L_K(D^K_{k,l})$, and the result follows.
\end{proof}

\section{Proof of Theorem \ref{main theorem}}\label{section bounded denominators}

Let $\mcO_K$ be the integral closure of $K[j,1/j]$ in $\cK_K$.

\begin{prop}\label{bounded denominators}
For every $\phi\in\mcO_K$, there exists $0\ne a\in A$ such that the $t$-expansion of $a\phi$ belongs to $A((t))$.
\end{prop}

\begin{proof}
Let $B:=A((t))=A[[t]][1/t]$ and $S:=A-\{0\}$. We identify $\cK_K$ with its image in $K((t))$ under the $t$-expansion map. By \S\ref{subsection modular polynomial}, the $t$-expansions of $j$, $1/j$ and $\theta:=j(\n z)$ belong to $B$. Hence $\cK_K=K(j,\theta)$ is contained in the fraction field $\mathrm{Frac}(B)$ of $B$, and $K[j,1/j]\subseteq S^{-1}B$. By \cite[Theorem 12.4]{Mat89}, $A[[t]]$ is a Krull domain, in particular a normal domain, and hence so are its localizations $B$ and $S^{-1}B$. Let $\phi\in\mcO_K$. Then $\phi$ is integral over $S^{-1}B$, and $\phi\in\mathrm{Frac}(B)=\mathrm{Frac}(S^{-1}B)$. Hence $\phi\in S^{-1}B$, i.e., $a\phi\in B$ for some $0\ne a\in A$. 
\end{proof}

We are now ready to prove our main theorem.

\begin{proof}[Proof of Theorem \ref{main theorem}]
We may assume that $k\equiv2l\pmod{q-1}$ and $0\le l\le q-2$. Let $M$ be either $M_{k,l}(\Gamma_0(\n))$ or $S_{k,l}(\Gamma_0(\n))$, and let $D^K$ be $D^K_{k,l}$ or $D'^K_{k,l}$, respectively. Let $N:=\dim_CM$, and let $M_K$ (resp., $M_A$) be the $K$-vector space (resp., $A$-module) of forms in $M$ with coefficients in $K$ (resp., $A$). By Proposition \ref{rationality}, we have $\dim_KM_K=N$.

First, we show that $M_A\otimes_AK=M_K$, i.e., for every $f\in M_K$, there exists $0\ne a\in A$ with $af\in M_A$. By Proposition \ref{rationality}, we have $f=F_{k,l}\phi$ with $\phi\in L_K(D^K)$. Since $D^K$ is supported on the points lying over $j=0$ and $j=\infty$, we have $v_P(\phi)\ge0$, i.e., $\phi\in\mcO_{X_K,P}$, for every closed point $P$ of $X_K$ with $j(P)\ne0,\infty$. Since $\cK_K$ is a finite extension of $K(j)$, it is a function field of one variable over $K$, and so every valuation ring of $\cK_K$ containing $K$, other than $\cK_K$ itself, is a discrete valuation ring (cf. \cite[Definition 1.1.4 and Theorem 1.1.6]{Sti09}). Hence, by \S\ref{section model}, every valuation ring of $\cK_K$ containing $K[j,1/j]$ is either $\cK_K$ itself or one of the rings $\mcO_{X_K,P}$ with $v_P(j)=0$, i.e., with $j(P)\ne0,\infty$, and $\phi$ lies in all of them. Since $\mcO_K$ is the intersection of all valuation rings of $\cK_K$ containing $K[j,1/j]$ (cf. \cite[Corollary 5.22]{AM69}), we get $\phi\in\mcO_K$. By Proposition \ref{bounded denominators}, there exists $0\ne a\in A$ such that $a\phi\in A((t))$. Since $F_{k,l}\in A((t))$, we get $af\in A((t))\cap K[[t]]=A[[t]]$, i.e., $af\in M_A$.

Next, choose a $K$-basis $f_1,\dots,f_N$ of $M_K$ such that $n_1<\dots<n_N$, where $n_i:=\ord_\infty f_i$, and let $a_f(n)$ denote the coefficient of $t^n$ in $f$. If $f=\sum_ic_if_i\ne0$ and $i_0$ is the smallest index with $c_{i_0}\ne0$, then $a_f(n_{i_0})=c_{i_0}\,a_{f_{i_0}}(n_{i_0})\ne0$, since $\ord_\infty f_i>n_{i_0}$ for $i>i_0$. Hence the map $M_K\to K^N$, $f\mapsto(a_f(n_1),\dots,a_f(n_N))$, is injective, hence it is an isomorphism of $K$-vector spaces. Its restriction to $M_A$ is an injective $A$-linear map $M_A\hookrightarrow A^N$. Since $A$ is a principal ideal domain, $M_A$ is a free $A$-module of rank at most $N$. Again since $M_A\otimes_AK=M_K$, the rank of $M_A$ is $N$. Consequently, every $A$-basis of $M_A$ is a $K$-basis of $M_K$, and hence a $C$-basis of $M$ by Proposition \ref{rationality}. This completes the proof.
\end{proof}

\section*{Acknowledgements}
The author was supported by the project ``Implementation of cutting-edge research and its application as part of the Scientific Center of Excellence for Quantum and Complex Systems, and Representations of Lie Algebras'', PK.1.1.10.0004, co-financed by the European Union through the European Regional Development Fund -- Competitiveness and Cohesion Programme 2021--2027.

\section*{AI disclosure}

During the preparation of this article, the author used Claude Opus 5.5 (Anthropic) to find some references, to check the proofs and to improve the presentation of some of the results. The author takes full responsibility for all the results presented in the paper.

\end{document}